\documentclass[11pt]{article}
\usepackage{amsmath,amsthm,amssymb, mathrsfs, mathtools, csquotes, enumitem,  framed, float, blkarray, bigstrut, pifont, tikz, tikz-cd, hyperref, cleveref, comment,tcolorbox, mathtools}
\usepackage{lipsum}
\usepackage{adjustbox}
\usepackage[dvipsnames]{xcolor}
\usetikzlibrary{decorations.pathreplacing}

\usepackage[margin=1.5in]{geometry}
\usepackage[authoryear]{natbib}
\usepackage{xfrac}
\hypersetup{
    colorlinks=true,
    linkcolor=blue,
    filecolor=blue,      
    urlcolor=blue,
    citecolor=blue,
}

\theoremstyle{plain}
\newtheorem{theorem}{Theorem}[section]

\newtheorem*{claim}{Claim}
\newtheorem{lemma}[theorem]{Lemma}

\theoremstyle{definition}
\newtheorem{definition}[theorem]{Definition}

\newtheorem{example}[theorem]{Example}

\newcommand{\F}{\mathcal{F}}

\title{A finitely additive probability separating two modes of Bayesian convergence to the truth}
\author{Yuanshan Li}
\date{\today}

\begin{document}

\maketitle

\begin{abstract}
We describe a construction which gives a merely finitely additive measure over the Borel sets of the Cantor space $2^\omega$ that converges to the truth in a certain mode but not in another. The distinction between these modes of convergence does not show up in the usual countably additive setting. The separation answers a question left open by the works of \cite{nielsen2021convergence} and \cite{khan2026almost}. The constructions were produced by ChatGPT Astra and the author wrote the exposition.
\end{abstract}

\textbf{Acknowledgments.} The author is especially indebted to Snow Zhang for introducing the author to this topic and extensive discussions since September 2025. A joint paper with Zhang that more systematically treats this topic and its conceptual and philosophical aspects is in progress. 

\textbf{AI Statement.} The constructions in Sections 2 and 3 were produced in December 2026 by ChatGPT Astra during a chat session. The author directed the conversation and wrote the manuscript in a form amenable to human understanding. 

\section{Preliminaries}

For this paper, we shall consider finitely additive probability measures defined on the Cantor space $(2^\omega, \F)$ where $2^\omega$ is the set of countably infinite binary strings and $\F$ is the Borel $\sigma$-algebra. The measures are, in general, not countably additive. We introduce the following notations.

\begin{itemize}
    \item $2^{<\omega}$ denotes the set of finite binary strings, also viewed as the set of initial segments of the elements of $2^\omega$. The elements of $2^{<\omega}$ are denoted $\sigma, \tau,$ etc. 
    \item For $x\in 2^\omega$, $x^n$ denotes its initial segment with length $n$. The relation of initial segment is denoted $\prec$.
    \item Abusing notations, we identify a finite binary string $\sigma\in 2^{<\omega}$ with the set of infinite sequences that begin with it, that is, $\sigma$ can also denote the set $\{x\in 2^\omega: \sigma\prec x\}$. In particular, $x^n$ can denote the cone $\{y\in 2^\omega: y_i=x_i, \forall i\leq n\}$.
    \item When we specify members of $2^{<\omega}$, $\sigma0^{(n)}$ denotes the string $\sigma\underbrace{0\dots0}_{n\text{ counts}}$. If $n=0$ then $\sigma0^{(n)}=\sigma$. Concatenation symbols are omitted when context is clear. 
\end{itemize}

The central phenomenon of interest is known as Bayesian convergence to the truth, which appears in the following setting. Let $\mu$ be a finitely additive probability measure on $(2^\omega, \F)$. We say that $\mu$ \textit{has full support} if for any cone $x^n$, $\mu(x^n)>0$. The following conditional probability is therefore well-defined: let $A\in\F$ be a Borel set, denote

\[\mu_{n, A}(x)=\frac{\mu(x^n\cap A)}{\mu(x^n)}.\]

Bayesian convergence to the truth is the following theorem:

\begin{theorem}\label{convergencetothetruth}
Let $\mu$ be a finitely additive probability measure on the Cantor space with full support and $A\in\F$ be any Borel set. If $\mu$ is countably additive, then $\mu_{n, A}(x)$ converges to $1_A$, the characteristic function of $A$, almost surely. 
\end{theorem}

Here, we recall that a sequence of random variables $f_n$ converges to $f$ almost surely means that the set $\{x: f_n(x)\text{ converges to }f(x)\text{ pointwise}\}$ has measure 1. However, countable additivity is needed for Theorem \ref{convergencetothetruth} in the sense that the conclusion does not hold for all finitely additive probability measures. 

\begin{definition}
Let $\mu$ be a finitely additive probability measure on the Cantor space with full support, we say that $\mu$ \textit{converges to the truth almost surely} if the conclusion of Theorem \ref{convergencetothetruth} holds, that is, $\mu_{n, A}(x)$ converges to $1_A$ almost surely for all Borel sets $A$.
\end{definition}

When countable additivity is weakened to finite additivity, the notion of almost sure convergence fragments into a number of modes convergence that are not equivalent to each other. One of these modes is the following, whose definition is motivated by \cite[Lemma 2]{nielsen2021convergence}:

\begin{definition}\label{utdef}
Let $f, f_1,f_2,\dots$ be bounded random variables. We say \textit{$f_n$ converges to $f$ uniformly in tail} if for every $\delta, \epsilon>0$, there exists $S\in\mathcal{F}$ such that $\mu(S)>1-\delta$ and $N$ such that $\sup_{n\geq N}|f_n-f|<\epsilon$ on $S$.
\end{definition}

Another relevant mode is:

\begin{definition}\label{audef}
Let $f, f_1,f_2,\dots$ be bounded random variables. We say \textit{$f_n$ converges to $f$ almost uniformly} if for every $\delta >0$, there exists $S\in\F$ such that $\mu(S)>1-\delta$ and $|f_n-f|\to 0$ uniformly on $S$.
\end{definition}

While the above three notions are equivalent if the underlying measure is countably additive, they come apart without countable additivity. In particular, as evident from the following example, uniform tail convergence does not imply almost sure convergence in general.

\begin{example}\label{ut}
Let $\omega$ be the base space and $\mu$ be induced by a nonprincipal ultrafilter over $\omega$. Let $f_n(x)=\frac{1}{2^x}$ (note that $f_n$ stays the same function as $n$ increases). Let $f$ be the constant function $0$. 
\end{example}

Note that in the above example, for any $\epsilon$ there is always some $k$ such that when $x>k$, $f_n(x)<\epsilon$ for all $n$, and $\{x: x>k\}$ has $\mu$-measure $1$, which proves uniform tail convergence. On the other hand, clearly, there is no point where $f_n(x)$ pointwise converges to 0, so almost sure convergence fails.

In the specific setting of Bayesian convergence, we make the following definitions analogous to almost sure convergence to the truth.

\begin{definition}
Let $\mu$ be a finitely additive probability measure on the Cantor space with full support, we say that $\mu$ \textit{converges to the truth almost uniformly} if $\mu_{n, A}(x)$ converges to $1_A$ almost uniformly for all Borel sets $A$.
\end{definition}

\begin{definition}
Let $\mu$ be a finitely additive probability measure on the Cantor space with full support, we say that $\mu$ \textit{converges to the truth uniformly in tail} if $\mu_{n, A}(x)$ converges to $1_A$ uniformly in tail for all Borel sets $A$.
\end{definition}

Since these two convergence notions are fundamentally different under finite additivity, as evident from Example \ref{ut}, it is natural to conjecture they come apart in the Bayesian convergence setting as well. But the construction of measures witnessing various Bayesian convergence properties can be technical, since these properties assert convergence to the truth for \textit{all} Borel sets.  Still, we confirm the conjecture:

\begin{theorem} 
There is a finitely additive measure on the Cantor space with full support $\mu$ such that $\mu$ converges to the truth uniformly in tail but $\mu$ does not converge to the truth almost surely. 
\end{theorem}

This resolves an open question from \cite{khan2026almost}. 

\section{The Main Construction}

We are ready to describe the main construction. In this section, we let $D$ be the countable set of paths that are eventually 1. We need the following preparatory construction.

\begin{lemma}\label{lemmaA4}
 There is a finitely additive measure $Q$ with full support such that i) $Q(D)$=1; ii) $Q$ converges to the truth almost uniformly; iii) on $2^{<\omega}$, $Q$ agrees with the measure $P$ formed by sequentially tossing coins with biases $\frac{1}{2}, \frac{1}{4}, \dots$ towards 1. That is, for $\sigma\in 2^{<\omega}$, let $I(\sigma)$ be the set of positions of $1$, and $J(\sigma)$ be the set of positions of 0,
    
    \begin{equation}
        Q(\sigma)=P(\sigma)=1\cdot\prod_{i\in I(\sigma)}\frac{1}{2^i}\prod_{i\in J(\sigma)}(1-\frac{1}{2^i}).
    \end{equation}
\end{lemma}

Note that although the probability of tossing $1$ decreases exponentially as the number of tosses increases, $Q$ still thinks that the eventual 1 sequences have probability 1. An important feature produced by the construction is that $Q$ will continue to think so at every finite point, despite simultaneously holding that any finite sequence is likely to get many $0$s. This paradoxical situation is indeed possible, but we postpone the construction of $Q$ after the main construction. For now, we proceed under the assumption that there is some $Q$ with properties i)—iii).

$\mu$ is to be defined in two parts in relation to the shaded cones above the black nodes in the following figure. A node is colored black at the point when two successive 1s appear. 

\begin{figure}[H]
    \centering
    \resizebox{0.45\textwidth}{!}{\begin{tikzpicture}[
  x=1bp,y=1bp,line width=.8bp,line cap=round,
  tree vertex/.style={circle,draw=black,minimum size=6.6bp,
                 inner sep=0pt,outer sep=0pt},
  live/.style={tree vertex,fill=white},
  exited/.style={tree vertex,fill=black}
]
  \foreach \tipx/\tipy in {108/70,-18/105}{
    \begin{scope}[shift={(\tipx,\tipy)}]
      \fill[black!17] (0,0) -- (-18,31) -- (18,31) -- cycle;
      \draw (-18,31) -- (0,0) -- (18,31);
      \draw[line width=.55bp,dash pattern=on .65bp off 2bp]
        (-18,31) -- (18,31);
      \node[inner sep=0pt] at (0,21) {$P$};
    \end{scope}
  }

  \node[live] (root) at (0,0) {};
  \foreach \word/\parent/\x/\y/\state in {
    0/root/-72/35/live,    1/root/72/35/live,
    00/0/-108/70/live,     01/0/-36/70/live,
    10/1/36/70/live,       11/1/108/70/exited,
    000/00/-126/105/live,  001/00/-90/105/live,
    010/01/-54/105/live,   011/01/-18/105/exited,
    100/10/18/105/live,    101/10/54/105/live%
  }{
    \node[\state] (\word) at (\x,\y) {};
    \draw (\parent) -- (\word);
  }

  \node[inner sep=0pt] at (0,-12)
    {$0\;\longleftarrow\quad\emptyset\quad\longrightarrow\;1$};

  \node[anchor=south,align=center,inner sep=0pt]
    at (-18,141) {$2^{-N_{00}(0)}=1$\\$c_*Q(01)=1/8$};
  \node[anchor=south,align=center,inner sep=0pt]
    at (108,106) {$2^{-N_{00}(\emptyset)}=1$\\$c_*Q(1)=1/2$};
\end{tikzpicture}}
    \caption{A diagram that explains the definition of the measure $R$ and the relevant weights. The pattern goes on \textit{ad infinitum}.}
    \label{fig:R}
\end{figure}
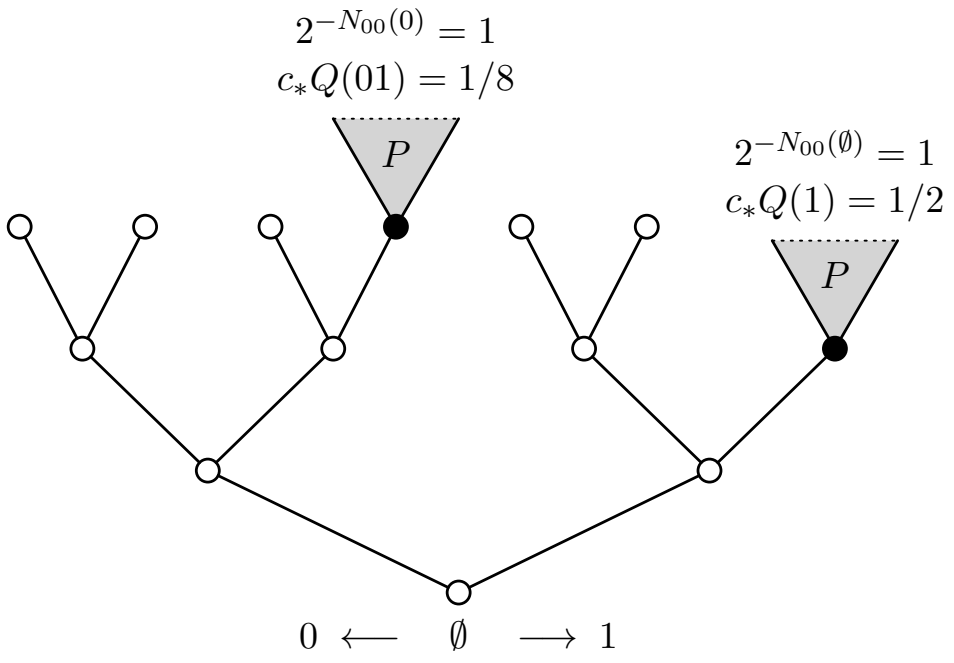

Let $F=\{x\in 2^\omega: 11\text{ does not show up in } x\}$, then $F$ is exactly the complement of the union of the shaded cones, so it is closed. Observe that $F$ is the range of the map $c: 2^\omega\rightarrow F$ defined by replacing each instance of $1$ with $10$, in fact $c$ is a homeomorphism. Also observe that the image of $2^{<\omega}$ under the natural map induced by $c$ is exactly the set of white nodes that ends with 0, together with the empty node. $c$ also induces the pushforward of the measure $Q$, supported on $F$, namely for $A\in \F$,

\[c_*Q(A)=Q(\{x: c(x)\in A\})=Q(c^{-1}(A)).\]

In particular, $c_*Q$ evaluates to 0 at the black nodes. On the other hand, we define another countably additive component of $\mu$, denoted $R$, as follows. Take $\tau$ in some shaded cone, it must have the form $\sigma11\rho$ where $\sigma11$ is the unique black node below $\tau$, we define

\begin{equation}
R(\tau)=2^{-N_{00}(\sigma)}c_*Q(\sigma1)P(\rho)
\end{equation}

where $N_{00}(\cdot)$ is the count of occurrences of 00s, and $P(\cdot)$ is computed according to (1). The value of $R$ at a white node is the infinite sum of its values at the black nodes which extend the white node. This results in a unique countably additive extension $R$, defined over the Borel sets $\F$. Intuitively, $R$ is formed by tossing coins with bias $\frac{1}{2}, \frac{1}{4}, \dots$ after reaching a black node, and the black nodes are assigned the specific weight $2^{-N_{00}(\sigma)}c_*Q(\sigma1)$. The point of this will be clear when we compute the conditional probability of $F$. Let

\[\mu=\frac{c_*Q+R}{1+R(2^\omega)},\]

where the division is for the sake of normalization to $1$. Note that by (2), $R(2^\omega)$ is clearly bounded so the quantity is well-defined. Since the black nodes are dense, each white node has positive $R$-measure, and so do black nodes, $\mu$ therefore has full support.

We are now in a position to verify that $\mu$ has the desired properties.

\begin{claim}
    $\mu_{n, F}$ does not converge on a set of positive measure. Consequently, $\mu$ does not almost surely converge to the truth.
\end{claim}

\begin{proof}
    Consider the set $D$ of paths that are eventually 1, consider $c(D)$, namely the set of paths that eventually has the pattern $1010\dots$. By Lemma \ref{lemmaA4} i), $Q(D)=1$, so $c(D)$ has positive $\mu$-measure. It suffices to argue that $\lim_n\mu_{n, F}(x)$ does not exist whenever $x$ ends with $1010\dots$.

    Indeed, once this pattern shows up, along the path $x$, we see the following:

    \begin{figure}[H]
    \centering
    \resizebox{0.2\textwidth}{!}{\begin{tikzpicture}[
  x=1bp,y=1bp,line cap=round,line join=round,
  every node/.style={inner sep=0pt,outer sep=0pt}
]
  \definecolor{tailblue}{RGB}{24,87,145}
  \draw[tailblue,line width=1.6bp]
    (0,0) -- (22,22) -- (0,44) -- (22,66) -- (0,88);
  \draw[tailblue,line width=1.4bp,dash pattern=on .6bp off 2.9bp]
    (0,88) -- (16,104) -- (9,111);
  \node[anchor=east,text=tailblue] at (6,111) {$x$};
  \foreach \x/\y in {0/0,22/22,0/44,22/66,0/88}{
    \draw[tailblue,fill=white,line width=.95bp] (\x,\y) circle[radius=2.4bp];
  }
  \foreach \basey in {22,66}{
    \begin{scope}[shift={(22,\basey)}]
      \draw[line width=.8bp] (2,2) -- (20,20);
      \fill[black!17] (20,20) -- (9,39) -- (31,39) -- cycle;
      \draw[line width=.8bp] (9,39) -- (20,20) -- (31,39);
      \draw[line width=.6bp,dash pattern=on .5bp off 2bp] (9,39) -- (31,39);
      \fill (20,20) circle[radius=2.5bp];
      \node at (20,33) {$P$};
    \end{scope}
  }
  \node[anchor=east] at (-6,0) {$\sigma$};
  \node[anchor=west,text=tailblue] at (28,21) {$x^n$};
  \node[anchor=east,text=tailblue] at (-6,44) {$x^{n+1}$};
  \node at (6,-15) {$0\;\longleftarrow\quad\longrightarrow\;1$};
\end{tikzpicture}}
    \caption{A diagram that shows the eventual behavior of $x\in c(D)$.}
    \label{fig:evenevent}
    \end{figure}
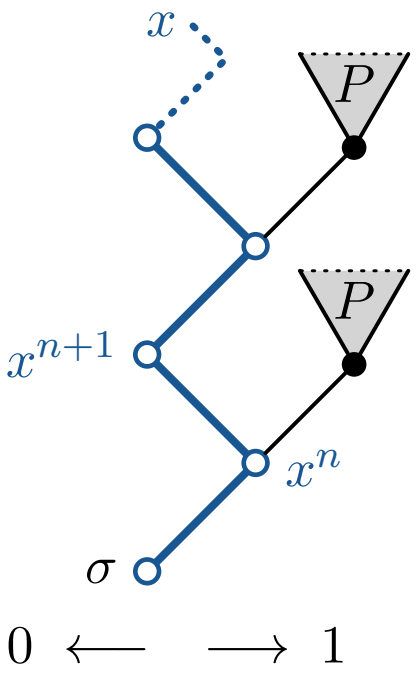
    
    Let $\sigma$ be the point where $1010\dots$ starts, and without loss of generality, let it end with 0. Let $N_{00}(\sigma)=L$. For any black node $\tau$ that extends $\sigma$ and has the form $x^n11$ (these are exactly the black nodes shown in the figure above), we have $N_{00}(x^n)=L$, so (2) evaluates to 
    
    \[R(\tau)=2^{-L}c_*Q(x^n1).\]
    
    Suppose $x^n$ extends $\sigma$ for odd-many times as in the figure, since $x^n1$ exits $F$, we have $x^n\cap F=x^{n+1}\cap F$, and so $c_*Q(x^{n+1})=c_*Q(x^n)$. Denote this quantity as $q_n$. We have
    
    \[\mu_{n, F}=\frac{q_n}{q_n+R(x^n)}, \mu_{n+1, F}=\frac{q_n}{q_n+R(x^{n+1})}=\frac{1}{1+\frac{R(x^{n+1})}{q_n}}\rightarrow 1.\]
    
    Since $R(x^n1)=2^{-L}q_n$, decomposing $R(x^n)$, we have

    \[\mu_{n, F}=\frac{q_n}{q_n+R(x^{n+1})+2^{-L}q_n}=\frac{1}{1+2^{-L}+\frac{R(x^{n+1})}{q_n}}\rightarrow \frac{1}{1+2^{-L}}.\]

    It suffices to argue that as $n\rightarrow\infty$, $\frac{R(x^{n+1})}{q_n}\rightarrow 0$, since $R(x^{n+1})$ is the sum of the measure of all shaded cones above $x^{n+1}$, we just need to count these cones. The following estimate is cumbersome but is routine once the notation and the effect of the map $c$ are unpacked.
    
    Since $x^{n+1}$ is white and ends with 0, $x^{n+1}=c(t)$ for some $t\in 2^m$. Then $q_n=c_*Q(x^{n+1})=Q(t)$. Every black node above $x^{n+1}$ has the form $c(tv)11$ for some $v\in 2^{<\omega}$. By definition of $R$,
    
\[
\begin{aligned}
R(c(tv)11)
&=2^{-N_{00}(c(tv))}c_*Q(c(tv)1)\\
&\leq c_*Q(c(tv)1)\\
&=Q(tv1).
\end{aligned}
\]

Now it suffices to sum over all $v$. By definition of $Q$, for $k\ge0$, 
\[
\begin{aligned}
\sum_{v\in 2^k}Q(tv1)
&=\sum_{v\in 2^k}Q(tv)\,2^{-(m+k+1)}\\
&=2^{-(m+k+1)}Q(t)\\
&=2^{-(m+k+1)}q_n.
\end{aligned}
\]

$R(x^{n+1})$ is the sum of the $R$-measures of the shaded cones above $x^{n+1}$, so
\[
\begin{aligned}
R(x^{n+1})
&=\sum_{k\geq 0}\sum_{v\in 2^k}R(c(tv)11)\\
&\leq q_n\sum_{k\geq 0}2^{-(m+k+1)}\\
&=2^{-m}q_n.
\end{aligned}
\]

Consequently,
\[
0\leq\frac{R(x^{n+1})}{q_n}\leq 2^{-m}\longrightarrow 0,
\]
where the last convergence follows since as $n\rightarrow\infty$, also $m\rightarrow\infty$.
\end{proof}

We see that for each path $x\in c(D)$ there is $L$ such that $\mu_{n, F}$ oscillates between $\frac{1}{1+2^{-L}}$ and $1$. However, different paths have different $L$ values which control the size of oscillation, and in fact the set of points with oscillation greater than any fixed positive value has measure 0, which is what one expects for uniform tail convergence.

\begin{claim}
    $\mu$ converges to the truth uniformly in tail for all Borel sets $A$.
\end{claim}
\begin{proof}
    We proceed by showing u.t. convergence for $F$, and then verify u.t. convergence for any Borel set $A\in\F$.

    For every $x\in F$, let $k_n(x)$ be the number of occurrences of $0$ in $x^n$, plus one if $x^n$ ends with $1$. Observe that $k_n(x)\geq n/2$, and writing $x=c(y)$ (since the range of $c$ is $F$), $c^{-1}(x^n)=y^{k_n(x)}$.

We now show that $\mu$ converges to the truth uniformly in tail. Fix $x\in F$. By the estimate in the previous claim, the error
\[
\begin{aligned}
1-\mu(F\mid x^n)
&=\mu(x^n\setminus F\mid x^n)\\
&=\frac{R(x^n)}{c_*Q(x^n)+R(x^n)}\\
&\leq \frac{R(x^n)}{c_*Q(x^n)}\\
&\leq 2^{-N_{00}(x^n)}+2^{-k_n(x)}\\
&\leq 2^{-N_{00}(x^n)}+2^{-n/2}.
\end{aligned}
\]

We proceed to get a uniform bound. Since $N_{00}(x^n)$ is nondecreasing in $n$,
\[
\sup_{n\geq N}|1-\mu(F\mid x^n)|
\leq 2^{-N_{00}(x^N)}+2^{-N/2}.
\]

Now fix $M\geq 1$ and let $m=\lfloor N/2\rfloor$.
Recall that $y$ is such that $x=c(y)$. Since each bit of $y$ is expanded to at most 2 bits, if the last $M+1$ bits of $y^m$
are all zero, then $N_{00}(x^N)\geq M$. (Note that if there are more than 3 successive 0s, the ones in the middle get double counted.) Hence,
for $m>M$,
\[
\begin{aligned}
c_*Q(\{x:N_{00}(x^N)<M\})
&\leq Q\left(\bigcup_{i=m-M}^{m}
\{y:y(i)=1\}\right)\\
&\leq \sum_{i=m-M}^{m}2^{-i}\\
&\longrightarrow 0.
\end{aligned}
\]
As expected since from the definition of $Q$ we should get many 0s with high probability. Consequently, for every $\epsilon>0$,
\[
c_*Q\left(\left\{x:
\sup_{n\geq N}|1-\mu(F\mid x^n)|>\epsilon
\right\}\right)\longrightarrow 0.
\]

This shows that u.t. convergence to the truth holds for $F$. Finally, we extend to all the Borel sets. Fix $A\in\mathcal F$. For every $x\in F$, since $\mu(A\mid x^n\cap F)=c_*Q(A\mid x^n)$, we have
\[
\begin{aligned}
|\mu(A\mid x^n)-\mathbf 1_A(x)|
&\leq 1-\mu(F\mid x^n)\\
&\quad+|c_*Q(A\mid x^n)-\mathbf 1_A(x)|.
\end{aligned}
\]

The $c_*Q$-measure of the first term converges uniformly in tail to zero, as shown above. For the second term,
writing $x=c(y)$, we have
\[
\begin{aligned}
&\sup_{n\geq N}|c_*Q(A\mid x^n)-\mathbf 1_A(x)|\\
&\quad\leq
\sup_{k\geq N/2}|Q(c^{-1}(A)\mid y^k)
-\mathbf 1_{c^{-1}(A)}(y)|.
\end{aligned}
\]
The desired convergence of the $c_*Q$-part of the error therefore follows from the almost uniform convergence of $Q$ to the truth. (Lemma \ref{lemmaA4} ii).)

Finally, we show the u.t. convergence of the $R$-part of the error. On each shaded cone, the conditional probability of $\mu$ reduces to a countably additive measure, which converges almost uniformly to the truth. Since $R$ is defined as a weighted sum of these countably additive measures on cones and there are countably many shaded cones, for every $\delta>0$ there are finitely many shaded cones whose union has $R$-measure greater than $R(2^\omega)-\delta$. Let $N$ be the maximum of the finitely many cutoffs witnessing uniform tail convergence on these cones, we obtain
\[
R\left(\left\{x:
\sup_{n\geq N}|\mu(A\mid x^n)-\mathbf 1_A(x)|
>\epsilon\right\}\right)\longrightarrow 0.
\]

Since $\mu=(c_*Q+R)/(1+R(2^\omega))$, it follows that
$\mu_{n, A}$ converges uniformly in tail to $1_A$.

\end{proof}

\section{The Preparatory Construction}

It remains to show that the required measure $Q$ exists. Recall that in this section, $D$ is the set of eventually 1 paths, and $Q$ has the counterintuitive property that despite the coin tosses above the tree have exponentially small probability of producing 1, $Q(D)=1$. Moreover, $Q$ needs to have a.u. convergence to the truth. Recall that $P$ is the measure formed by sequentially tossing coins with biases $\frac{1}{2}, \frac{1}{4}, \dots$ towards 1, formally given by (1). To achieve the other desired properties of $Q$, we need to construct specific two-valued measures $m_\sigma$ at some nodes $\sigma$ \textit{without changing the probabilities of the cones $P(\sigma)$}. $Q$ is going to be a weighted sum of $m_\sigma$. So constructed, $Q$ agrees with $P$ on the clopens and is going to satisfy the desired properties. Specifically, the action nodes $\sigma$ consist of the empty string and all finite binary strings which end with $1$. Let this set be $T$. Conceptually, $T$ is a subtree of $2^{<\omega}$ canonically isomorphic to $\omega^{<\omega}$, as seen from the following Figure. For every $\sigma\in T$, let $d_\sigma=\sigma0^\infty$. 

\begin{figure}[H]
    \centering
    \resizebox{0.25\textwidth}{!}{\begin{tikzpicture}[
  x=0.95cm,y=0.95cm,
  line cap=round,line join=round,
  every node/.style={font=\normalsize},
  edge/.style={line width=0.85pt},
  dot/.style={circle,draw=black,line width=0.75pt,
              inner sep=0pt,minimum size=4.4pt},
  active/.style={dot,fill=black},
  zero/.style={dot,fill=white}
]
  \draw[edge] (0,-1.65)
    .. controls (-0.35,-1.05) and (0.35,-0.62) .. (0,0);
  \fill (0,-1.65) circle (1.5pt);

  \draw[edge] (0,0) -- (-2.42,3.388);
  \draw[edge,dash pattern=on 0.65pt off 3pt]
    (-2.42,3.388) -- (-3.12,4.368)
    node[above left,inner sep=2pt] {$d_\sigma$};

  \foreach \j in {0,...,5}{
    \draw[edge] ({-0.44*\j},{0.616*\j})
      -- ++(0.60,0.60) node[active] {};
  }
  \foreach \j in {1,...,5}{
    \node[zero] at ({-0.44*\j},{0.616*\j}) {};
  }
  \node[active,label=right:$\sigma$] at (0,0) {};

  \foreach \j in {1,2,3}{
    \fill ({-1.60-0.125*\j},{3.68+0.175*\j}) circle (0.7pt);
  }
  \node at (0,-2.25) {$0\;\longleftarrow\quad\longrightarrow\;1$};
\end{tikzpicture}}
    \caption{A schematic diagram that displays a generic action node $\sigma\in T$ and its subsequent ones. The nodes in $T$ are colored black.}
    \label{fig:placeholder}
\end{figure}
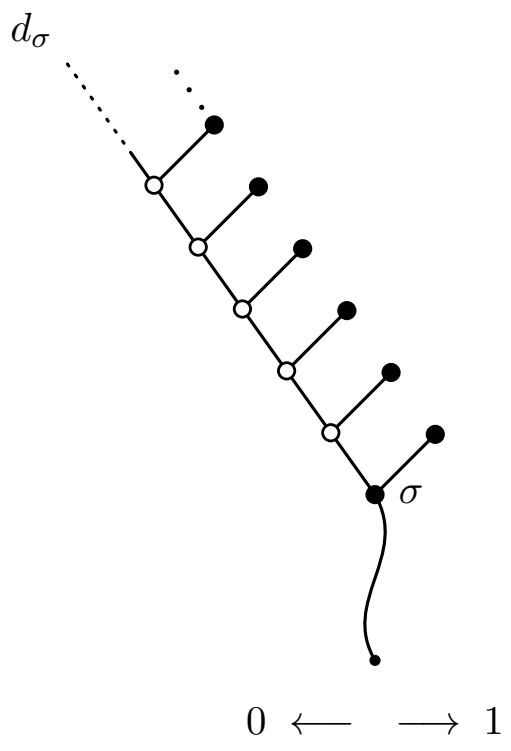

Observe that the countably additive probability measure $P$ induced by (1) is concentrated on the countable set $\{d_\sigma:\sigma\in T\}$. We need to redistribute the masses $P(d_\sigma)$ to the eventually 1 sequences $D$, so that $Q(D)$ has measure 1, while maintaining $Q(\sigma)=P(\sigma)$.

More precisely, to each $\sigma$ we shall assign a two-valued finitely additive measure $m_\sigma$ that classifies the Borel sets into 0 or 1, subjected to the following requirements.

\begin{enumerate}
    \item If $\tau\in 2^{<\omega}$, seen as a cone, $m_\sigma(\tau)=1$ iff $d_\sigma\in \tau$.
    
    \item For every $\sigma\in T$ and every finite collection $G\subseteq\F$, there is $d\in D$ with $\sigma\prec d$ such that i) for all $A\in G$, $m_{\sigma}(A)=1$ iff $d\in A$; ii) this assignment stays the same along $d$, meaning that for any $A\in G$ and any $\tau\in T$ with $\sigma\preceq\tau$ and $\tau\prec d$, $m_{\tau}(A)=1$ iff $d\in A$. 
\end{enumerate}

If $d$ has the property stated in Requirement 2 with respect to $G$ and $\sigma$, we call $d$ a $G$-witness at $\sigma$. Then Requirement 2 can be restated as for every $\sigma$ and $G$, there is a $G$-witness at $\sigma$.

Note that Requirement 2 implies in particular that $m_\sigma(D\cap\sigma)=1$ for all $\sigma$ (take $G$ to be $\{D\}$). It also implies that $m_\sigma$ is finitely additive, since any $G$-witness $d$ ensures finite additivity is not violated by $G$, and $G$ ranges over all finite collections of Borel sets.

\begin{claim}
    There is a family of assignment $m_\sigma: \sigma\in T$ that satisfies Requirements 1 and 2.
\end{claim}

\begin{proof}
    We proceed by transfinite recursion. Begin assigning all the cones according to Requirement 1 at all nodes $\sigma\in T$. This wouldn't violate Requirement 2 since for any $\sigma$ and any finite collection $G$ of cones, we can extend $\sigma$ with 0s beyond the maximal length of the cones in $G$ (which decides membership in all cones), and adjoin $1^\infty$. This forms a $G$-witness $d$, since $d$ meets all the cones with $m_\sigma$-value 1, and avoids all the cones with $m_\sigma$-value 0. 
    
    Next, well-order the rest of the Borel sets. It suffices to prove the following one-step extension lemma.
\end{proof}

\begin{lemma}
    Let $\F_\alpha\subseteq\F$ be any initial segment of the Borel sets in the well-ordering and let $E\in\F\setminus\F_\alpha$. Suppose the $m_\sigma$-values for all sets in $\F_\alpha$ are already decided for all $\sigma$, and the values do not contradict Requirement 2, that is, for any $\sigma$ and finite $G\subseteq\F_\alpha$ there is a $G$-witness. Then we can define $m_\sigma(E)$ at all $\sigma$ in a way that preserves Requirement 2, in the sense that for any $\sigma$ and finite $G\subseteq\F_\alpha\cup\{E\}$ there is a $G$-witness.
\end{lemma}

\begin{proof}

For every \(\sigma\in T\), consider the following two-player game \(G_E(\sigma)\). Player II tries to construct an infinite play, whereas Player I tries to stop the construction at finite stage. The game starts at $\sigma$.

\begin{itemize}
    \item Player I chooses a finite collection \(G\subseteq\F_\alpha\).
    \item Player II chooses a \(G\)-witness \(d\) at the current node such that \(d\in E\).
    \item Player I chooses any subsequent node in $T$ along \(d\), and the game continues from that node.
    \item Player I wins if Player II is unable to move. Player II wins if the game continues indefinitely. 
\end{itemize}

Since the game is open (in the product topology of the space of all possible plays), it is determined by the Gale–Stewart open determinacy theorem. Define
\[
m_\sigma(E)=
\begin{cases}
1&\text{if Player II wins at }\sigma\\
0&\text{if Player I wins at }\sigma
\end{cases}
\]

We verify that Requirement 2 is preserved. Fix a finite collection \(G\subseteq\mathcal\F_\alpha\), we just need to construct a $G\cup\{E\}$-witness for each $\sigma$.

\textit{Case 1}. Player II wins at \(\sigma\). Let Player I open the game by choosing \(G\), and let \(d\) be Player II's response according to a winning strategy. Since the game continues along $d$, Player II wins at every node along $d$, so $m_\tau(E)$ is always assigned to be 1 for $\sigma\preceq\tau\prec d$. Since $d\in E$ and is a $G$-witness, it is a \(G\cup\{E\}\)-witness.

\textit{Case 2}. Player I wins at \(\sigma\). Fix a winning strategy for Player I. It suffices to use this strategy to find a \(G\)-witness \(d\in E^c\) that only crosses nodes where Player I wins.

Start with $\sigma$, suppose that the winning strategy chooses some finite \(H\subseteq F_\alpha\) at $\sigma$. By the inductive hypothesis, there is a \(G\cup H\)-witness \(d\) at $\sigma$. Without loss of generality, we may assume that if \(d\) crosses a node at which Player II wins, then \(d\in E\) and thereafter crosses only nodes at which Player II wins. Indeed, otherwise, at the first such node \(\tau\), by Case 1, there is a $G\cup H$-witness $\tau^+\in E$ that only crosses nodes where II wins. Let $d'$ be the path that follows $d$ and switches to $\tau^+$ at $\tau$. $d'$ remains a $G\cup H$-witness and $d'\in E$. So the following cases are exhaustive:

\begin{itemize}
    \item $d\in E^c$ and $d$ never crosses a node where Player II wins, then we are done since whenever $\tau\prec d$, $m_\tau(E)=0$.
    \item $d\in E$ and never crosses a node where Player II wins, in which case let Player II play $d$.
    \item $d\in E$ and crosses a node where Player II wins, in which case let Player II play $d'$ as defined above.
\end{itemize}

If the second case or third case takes place, Player I responds by choosing a node where I wins on the path $d$ II just played, following the winning strategy, and the game goes on from there. If the third case takes place, then I must choose a node below $\tau$, otherwise II wins. Since I is winning, at some finite stage we run into the first situation. This induces a sequence $d_1, d_2, \dots, d_n$ with $d_{i+1}$ branching out from $d_i$ at some finite stage, and $d_n$ never crosses II's winning nodes, and $d_n\in E^c$. From $\sigma$ we follow $d_1$, and once we meet $d_2$ we switch to $d_2$, and so on. This forms a path that never goes through II's winning nodes which eventually agrees with $d_n$, so it is in $E^c$, as desired.
\end{proof}

Now we are prepared to define the measure $Q$. 

\begin{proof}[Proof of Lemma \ref{lemmaA4}]
\medskip

Let $w_\sigma=P(\{d_\sigma\})$, since the probability of obtaining any $1$ after stage $n$ is at most
\[
\sum_{i>n}2^{-i}=2^{-n},
\]
we have
\[
\sum_{\substack{\sigma\in T\\|\sigma|\leq n}}
w_\sigma\geq 1-2^{-n}.
\]
In particular, the weights sum to one.

Let

\[
Q(A)=\sum_{\sigma\in T}w_\sigma m_\sigma(A),
\]

we verify that $Q$ has the desired properties, namely i) $Q(D)$=1; ii) $Q$ has a.u. convergence to the truth; iii) on $2^{<\omega}$, $Q$ agrees with $P$. Clearly, i) and iii) holds by definition.

It remains to verify almost uniform convergence to the truth. Fix $A\in\mathcal F$. We follow a path $x$ up to stage $n$, let $\sigma_n(x)$ be the longest node in $T$ visited by $x^n$, also abbreviated $\sigma$.

By the coin toss procedure, at the $n$th stage we toss coin with bias $1/2^{n+1}$ to 1, and so on. We have
\[
\frac{w_{\sigma}}{P(x^n)}
=\prod_{i>n}(1-2^{-i})
\geq 1-2^{-n}.
\]

That is, most of the $P$-mass goes to $d_{\sigma}$. But in $Q$, these $P$-masses get redistributed to the sets that enter $m_{\sigma}$. So if $m_{\sigma}(A)=1$ then $Q(A\mid x^n)\ge\frac{w_\sigma}{P(x^n)}$, and if $m_{\sigma}(A)=0$ then $Q(A^c\mid x^n)\ge\frac{w_\sigma}{P(x^n)}$. Consequently,

\[
|Q(A\mid x^n)-m_{\sigma}(A)|\le 1-\frac{w_\sigma}{P(x^n)}
\leq 2^{-n}.
\]

We just need to argue that $m_{\sigma_n(x)}$ almost uniformly converges to the truth. For each $N$, let

\[
G_N=\left\{x\in D:
\forall n\geq N,\;
m_{\sigma_n(x)}(A)=1_A(x)
\right\}.
\]

We claim $Q(G_N)\geq 1-2^{-N}$.
To see this, fix any $\sigma\in T$ with
$|\sigma|\leq N$. By Requirement 2, there exists
an $\{A,G_N\}$-witness $x$ at $\sigma$.
Since $x$ is an $\{A\}$-witness at $\sigma$,
we have $x\in A$ iff $m_\sigma(A)=1$ whenever $\sigma\prec x$, in particular, $x\in G_N$, since $x$ is also an $\{G_N\}$-witness, $m_\sigma(G_N)=1$.

It follows that
\[
Q(G_N)\geq
\sum_{\substack{\sigma\in T\\|\sigma|\leq N}}
w_\sigma
\geq 1-2^{-N}.
\]

So indeed, for $x\in G_N$ and every $n\geq N$,
\[
|Q(A\mid x^n)-1_A(x)|\leq 2^{-n},
\]

which proves almost uniform convergence to the truth.

\end{proof}

\bibliographystyle{plainnat}
\bibliography{bib}

@article{nielsen2021convergence,
  title={Convergence to the Truth Without Countable Additivity},
  author={Nielsen, Michael},
  journal={Journal of Philosophical Logic},
  volume={50},
  number={2},
  pages={395--414},
  year={2021},
  publisher={Springer}
}

@article{khan2026almost,
  title={Almost-Uniform Bayesian Convergence to the Truth Is Not Characterized by Countable Additivity on Conditional Hitting Times},
  author={Khan, M Ali and Pedersen, Arthur Paul and Stinchcombe, Maxwell B},
  journal={arXiv preprint arXiv:2609.20683},
  year={2026}
}

\end{document}